\documentclass[12pt]{article}
\usepackage{amsmath}
\usepackage[dvipsnames,usenames]{color}
\usepackage{amsfonts}
\usepackage{mathrsfs}
\usepackage{amssymb}
\usepackage{amsthm}
\usepackage[left=24mm,right=24mm,top=25mm,bottom=25mm]{geometry}
\usepackage[hidelinks,bookmarksnumbered]{hyperref}
\newtheorem{theorem}{Theorem}[section]
\newtheorem{lemma}[theorem]{Lemma}
\theoremstyle{remark}

\newcommand{\spn}{\operatorname{span}}
\newcommand{\ov}{\overline}
\newcommand{\w}{\widetilde}
\newcommand{\norm}[1]{\lVert #1\rVert}
\newcommand{\ip}[2]{\langle #1,#2\rangle}
\newcommand{\floor}[1]{\left\lfloor #1\right\rfloor}
\numberwithin{equation}{section}

\title{Degree estimates for rational proper maps between balls}
\author{Jiaqing Chen, Yun Gao{\footnote{Supported by the National Natural Science Foundation of China (Grant No. 12471042 and 12471078.)}} , Wanke Yin{\footnote{Supported by Hubei Provincial Innovation Group Project (Grant No. 2025AFA044)}} , and Pingsan Yuan{\footnote{Supported by the China Postdoctoral Science Foundation (Grant No. 2026M802747) and the Postdoctoral Project of Hubei Province (Grant No. 2026HBBSHJD084)}}}
\date{}

\begin{document}

\maketitle

\begin{abstract}
	Let $D_n(N)$ denote the maximal degree of a rational proper
	holomorphic map from $\mathbb{B}^n$ to $\mathbb{B}^N$. For $3\leq n\leq N<n^2+\binom{n-2}{2}$,
	we prove that
	$$
		D_n(N)=\floor{\frac{N-1}{n-1}}.
	$$
	For each $n\geq 3$, we establish the general upper bound
	$D_n(N)\leq C_n N^{n/(n-1)}$.
	For each fixed $n\geq 2$ and all sufficiently large $N$, we
	construct non-degenerate proper polynomial embeddings
	$F\colon\mathbb{B}^n\to\mathbb{B}^N$ with degree
	$$
		\deg F\geq c_n N^{1+\frac{1}{n(n-1)}},
	$$
	where $c_n>0$ depends only on $n$.
	Thus D'Angelo's conjectured bound holds in the stated range of
	small target dimensions, but fails for every fixed $n\geq 2$ once $N$ is
	sufficiently large.
	We prove the upper bounds by combining orthogonality with the
	moving line and moving orthogonal hyperplane methods. To build the examples, we take orthogonal projections on homogeneous polynomials and solve a triangular system to cancel coordinates one by one.
\end{abstract}

\medskip

\section{Introduction}

Let $\mathbb{B}^n$ be the unit ball in $\mathbb{C}^n$.
We study upper and lower bounds for the degree of a rational proper holomorphic map $F:\mathbb{B}^n\to\mathbb{B}^N$.
Let $\w F=(\w F_0,...,\w F_N)$ be a
reduced homogeneous lift of the rational extension
$F:\mathbb{P}^n \dashrightarrow \mathbb{P}^N$. The degree $d=\deg F$
is the common degree of the nonzero components of $\w {F}$.  Write $D_n(N)$ for the maximal degree among such maps. A longstanding conjecture of D'Angelo \cite[\S 2]{DA16} predicts that
\begin{equation}\label{DC}
D_n(N)=\begin{cases}
	2N-3, & n=2,\\
	\floor{\dfrac{N-1}{n-1}}, & n\geq3.
\end{cases}
\end{equation}

For monomial maps, the conjectured bounds are sharp. This was proved
by D'Angelo--Kos--Riehl \cite{DKR03} for $n=2$ and by
Lebl--Peters \cite{LP12} for $n\geq 3$.

The bounds \eqref{DC} are also known when $N$ is small relative to $n$.
The results of Cima--Suffridge \cite{CS83}, Faran \cite{Fa86}, and
Huang \cite{Hu99} give $D_n(N)=1$ for $n<N\leq 2n-2$.
For $n=2$, Faran \cite{Fa82} and Hu--Shi--Yuan \cite{HSY26} proved \eqref{DC} for $N=3$ and $N=4$, respectively.
For $n\geq 3$, the results of Huang--Ji \cite{HJ01}, Hamada \cite{Ha05}, Huang--Ji--Xu \cite{HJX06} and Andrews-Huang-Ji-Yin \cite{AHJY15} give $D_n(N)= 2$ for $2n-1\leq N\leq 3n-3$. Subsequently, Ji--Yin \cite{JY20} showed that $D_n(N)= 3$ for  $3n-2\leq N\leq 4n-6$.

For general rational proper holomorphic maps, Forstneri\v{c} \cite[Theorem~1.4]{Fo89} obtained the bound $D_n(N)\leq N^2(N-n+1)$ for any $2\leq n<N$.
In dimension $n=2$,  the degree $2N-3$ examples in \cite[\S 2]{DKR03} and Meylan's estimate \cite[Theorem~1.4]{Me06} give
$$
2N-3\leq D_2(N)\leq\binom {N}{2}.
$$
Recently,
Grundmeier \cite[Theorem~1(b), (c)]{Gr26} constructed nondegenerate proper polynomial maps from $\mathbb{B}^2$ to $\mathbb{B}^N$ of degree $3N-15$ for every $N\geq 13$.
For $N=3k^2+1$ with $k\geq 2$, he also constructed maps of degree $2k^2(k+1)$, which grows on the order of $N^{3/2}$ along this sequence.
Since $3N-15>2N-3$ for $N\geq 13$, these results provide the first counterexamples to D'Angelo's
conjectured degree bound \eqref{DC}.

For $n\geq 3$, D'Angelo--Lebl \cite[Corollary~2]{DL09} proved that
\begin{equation}\label{dlbound}
\deg F \leq \frac{N(N-1)}{2(2n-3)}
\end{equation}
for every rational proper map $F \colon \mathbb{B}^n \to \mathbb{B}^N$. For fixed $n$, our first theorem improves
this $O(N^2)$ estimate to $O(N^{1+1/(n-1)})$.
\begin{theorem}\label{large}
	Let $F \colon \mathbb{B}^n \to \mathbb{B}^N$ be a rational proper holomorphic map with
	$3 \leq n \leq N$. Then
	$$
	\deg F \leq \frac{N-1}{n-1}\,\big((n-1)!\,N \big)^{1/(n-1)}.
	$$
\end{theorem}

When $N$ is small relative to  $n$, we can obtain the exact value of
$D_n(N)$ conjectured by D'Angelo.

\begin{theorem}\label{small}
	Let $3 \leq n \leq N<n^2+\binom{n-2}{2}$. Then
	$$
	D_n(N)=\floor{\frac{N-1}{n-1}}.
	$$
\end{theorem}

However, for each fixed $n\geq 2$, D'Angelo's conjecture fails
for all sufficiently large $N$.
\begin{theorem}\label{lower}
	For each fixed $n\geq2$, there exists a constant $c_n>0$ such that
	for every sufficiently large $N$, there is a proper polynomial
	embedding $F\colon\mathbb{B}^n\to\mathbb{B}^N$ with $F(0)=0$ and linearly
	independent components satisfying
	\begin{equation}\label{growth}
		\deg F\geq c_n N^{1+1/(n(n-1))}.
	\end{equation}
	
\end{theorem}

For $n=2$, Grundmeier \cite[Theorem~1(c)]{Gr26} obtained the
growth exponent in \eqref{growth}. He also proved that $D_3(11)\geq 6$ \cite[Theorem~1(a)]{Gr26}.
Theorem~\ref{lower} shows that for each fixed $n\geq 2$, no linear function of $N$ bounds the degrees of proper polynomial embeddings from $\mathbb{B}^n$ to $\mathbb{B}^N$. 
In particular, D'Angelo's conjecture fails for all sufficiently large $N$.

Meylan \cite{Me06} proved her bound by solving linear equations on a Segre line. By differentiating the reflection identity $j$ times, she got an equation whose coefficients have degree at most $j$. 
The degree is bounded by the sum of the orders of differentiation from Cramer's rule.
In \cite{DLP07}, D'Angelo--Lebl--Peters pull $F$ back to $\mathbb{B}^2$ by a proper monomial map.
In suitable coordinates, the pullback has degree $(2n-3)\deg F$. Meylan's estimate then gives \eqref{dlbound}.

In Section~\ref{proofs}, we regard $F$ as an orthogonal map following the idea in \cite{GN23,GN24}. 
We choose mutually orthogonal tangent lines at a boundary point $P$.
By orthogonality, we obtain a bound for the number of equations determining $F$ on each line.

For $n\geq3$, we can get several independent equations of the same order by varying the point of differentiation in $L^\perp$. 
We reformulate these differential conditions in terms of the orders of vanishing along $L^\perp$ in $P^\perp$. 
By moving this hyperplane, we obtain a bound for the order of differentiation needed to determine $F|_L$. Hence we prove Theorem~\ref{large}.

In the proof of Theorem~\ref{small}, we adapt an idea from Kim--Zaitsev \cite{KZ13,KZ15}, who use Cartan's method of moving frames in their works on bounded symmetric domains. When a line moves through a fixed point, we differentiate
certain vectors in the span of its lifted image and then
compare the images of two orthogonal lines.

The construction for Theorem~\ref{lower} is given in
Section~\ref{examples}.

\section{The degree on a general line}\label{proofs}
\subsection{Orthogonality and the images of lines}\label{line}

We equip $\mathbb{C}^{n+1}$ with the Hermitian form
$$
\langle Z, W\rangle_{1,n}=Z_0\ov{W_0}-\sum_{i=1}^n Z_i\ov{W_i}
$$
and $\mathbb{C}^{N+1}$ with the analogous form $\langle \cdot, \cdot \rangle_{1,N}$. The positive and null points of $\mathbb{P}^n$ form $\mathbb{B}^n$ and $\partial\mathbb{B}^n$, respectively.

Following Gao--Ng \cite{GN23,GN24}, we regard the proper map $F$ as an orthogonal map in the sense that $Z\perp W$ implies
$\w F(Z)\perp\w F(W)$. Thus
\begin{equation}\label{inc}
	\langle \w F(Z), \w F(W) \rangle_{1,N}
    =\langle Z, W \rangle_{1,n}\,M_F(Z,\ov W),
\end{equation}
where $M_F$ is the multiplier of $F$ (see~\cite{GN18}).

For a general line $L\subset\mathbb{P}^n$, we have $\deg(F|_L)=d$.
Choose $\alpha,\beta\in\mathbb{C}^{n+1}$ spanning $L$ and write
$$
\w F(t_0\alpha+t_1\beta)
=\sum_{k=0}^d c_k(\alpha,\beta)\,t_0^{d-k}t_1^k,
\qquad c_k(\alpha,\beta) \in \mathbb{C}^{N+1}.
$$
Let $M(\alpha,\beta)$ be the matrix with columns $c_0,...,c_d$.
Its column space is $E=\spn_{\mathbb{C}}\w F(L)$ and its rows
are the coefficient vectors of $\w F_0|_L,...,\w F_N|_L$.
The rank is maximal since $L$ is general. Then
\begin{equation}\label{coeff}
	\operatorname{rank} M(\alpha,\beta)=\dim E
	=\dim \spn_{\mathbb{C}}\{\w F_0|_L,...,\w F_N|_L\}:=s+1.
\end{equation}
Since $F|_L$ is nonconstant, $s\geq 1$. The matrix $M(\alpha,\beta)$ has $d+1$ columns, so $s\leq d$.

To bound $s$, we restrict $F$ to $n-1$ mutually orthogonal complex
tangent lines at a boundary point $P=[1:x]$ with $\norm x=1$. Let
$v_1,...,v_{n-1}$ be an orthonormal basis of
$x^\perp\subset\mathbb{C}^n$, and let $L_i$ be the line $z=x+tv_i$ spanned
by $\alpha=(1,x)$ and $\beta_i=(0,v_i)$. Then
$$
\langle \alpha, \alpha \rangle_{1,n}
=\langle \alpha, \beta_i \rangle_{1,n}=0,\qquad
\langle \beta_i, \beta_j \rangle_{1,n}=-\delta_{ij},
$$
so $P\perp L_i$ and $L_i\perp L_j$ for $i\ne j$.

For a general pair $x,v\in\mathbb{C}^n$, the line $z=x+tv$ misses the
base locus of $F$ and
$$
\w F_0(1,x)\ne0,\qquad
\operatorname{rank}M((1,x),(0,v))=s+1.
$$
We can make this choice for all $n-1$ tangent lines at the same
point. Indeed, let $\mathcal U$ be any given nonempty Zariski open set of pairs
$(x,v)$. Write $X=(x,v_1,...,v_{n-1})\in M_n(\mathbb{C})$ with the
vectors being its columns. For each $i$, the projection $X\mapsto(x,v_i)$
is surjective, hence the condition $(x,v_i)\in\mathcal U$ defines a
dense Zariski open subset of $M_n(\mathbb{C})$.  Since $U(n)$ is Zariski dense in $M_n(\mathbb{C})$, the intersection of these
open sets must  meet $U(n)$.
\begin{lemma}\label{lines}
We have $(n-1)s\leq N-1$. Moreover, for $1\leq r\leq n-1$, let
$L_1,...,L_r$ be general lines through a common general point
that span an $r$-plane. Then the restrictions of
$\w F_0,...,\w F_N$ to
$L_1\cup\cdots\cup L_r$ span a space of dimension $rs+1$.
\end{lemma}
\begin{proof}

Choose $x,v_1,...,v_{n-1}$ as above and let $L_i$ be the tangent
line through $P=[\alpha]=[1:x]$ in the direction $v_i$. Write
$$
a=\w F(\alpha),\qquad E_i=\spn_{\mathbb{C}}\w F(L_i).
$$
Then $a\ne 0$ and $\dim E_i=s+1$ for each $i$. By \eqref{inc},
$a$ is null and 
$$
\mathbb{C} a\subset E_i\subset a^\perp,\qquad E_i\perp E_j\quad(i\ne j).
$$
Notice that $\langle \cdot, \cdot \rangle_{1,N}$ has signature $(1,N)$, hence the induced form on $a^\perp/\mathbb{C} a$ is negative definite. 
The subspaces $E_i/\mathbb{C} a$ have dimension $s$ and are mutually orthogonal. Since $\dim(a^\perp/\mathbb{C} a)=N-1$, we obtain
\begin{equation}\label{orth}
    (n-1)s \leq N-1.
\end{equation}
By applying this argument for the first $r$ lines, we get
$\dim(E_1+\cdots+E_r)=rs+1$.

For arbitrary lines $L_1,...,L_r$ through $[\alpha]$, write
$L_i= \mathbb P(\operatorname{span}_{\mathbb{C}}\{\alpha,\beta_i\})$. Then
the rank of the joint restriction is
$$
\operatorname{rank}\big[M(\alpha,\beta_1)\ \cdots\
M(\alpha,\beta_r)\big]=\dim(E_1+\cdots+E_r).
$$
If $\w F(\alpha)\ne 0$, each $E_i$  contains
$\mathbb{C}\w F(\alpha)$ and has dimension at most $s+1$.
Thus $\dim(E_1+\cdots+E_r)\le rs+1$.
For the tangent lines chosen above, some minor of order $rs+1$ is nonzero. Since the minor is a polynomial
in $\alpha,\beta_1,...,\beta_r$, it is nonzero for a general
choice of these vectors. Hence for $r$ general lines through a general point, the joint restriction has rank
$rs+1$.
\end{proof}

\subsection{Linear equations on a projective line}\label{reflection}

Choose a boundary point $P=[\alpha]$ and a tangent line $L$ as
in Section~\ref{line}. Here $\alpha=(1,x)$ and $\beta=(0,v)$ span
$L$, with $\norm x=\norm v=1$ and $\ip vx=0$. The line $L$ misses
the base locus of $F$ and $E=\spn_{\mathbb{C}}\w F(L)$ has dimension
$s+1$. By the proof of Lemma~\ref{lines}, the induced form on
$E/\mathbb{C}\w F(\alpha)$ is negative definite. Hence
\begin{equation}\label{rad}
	E\cap E^\perp=\mathbb{C}\w F(\alpha).
\end{equation}

Fix a basis of $E$, and write $\w F(\alpha+t\beta)$
in this basis as
$$
g(t)=(g_0(t),...,g_s(t))^T\in\mathbb{C}[t]^{s+1}.
$$
Since $L$ avoids the base locus of $F$, the polynomials
$g_0,...,g_s$ have no common zero, and
$\w F(\beta)\ne0$. The coefficient of $t^d$ in
$\w F(\alpha+t\beta)$ is $\w F(\beta)$,
so $\max_k\deg g_k=d$.

\begin{lemma}\label{cramer}
    Let $A(t)$ be an $s\times(s+1)$ polynomial matrix with
    $\operatorname{rank}A(0)=s$ and $A(t)g(t)=0$. If every
    entry in the $i$-th row has degree at most $j_i$, then
    \begin{equation}\label{minors}
        d\leq j_1+\cdots+j_s.
    \end{equation}
\end{lemma}

\begin{proof}
    Number the columns of $A(t)$ from $0$ to $s$.
    Let $A_{\widehat{k}}(t)$ be the $s\times s$ matrix obtained
    by deleting column $k$ of $A(t)$. Define
    $$
    \Delta_k(t)=(-1)^k\det A_{\widehat{k}}(t),
    \qquad k=0,...,s,
    $$
    and put $\Delta(t)=(\Delta_0(t),...,\Delta_s(t))^T$.
    Expanding by cofactors, we get $A(t)\Delta(t)=0$.

    Since $\operatorname{rank} A(0)=s$, some $s\times s$ minor is nonzero
    at $t=0$. Thus $\Delta(0) \neq 0$, and the kernel of $A(t)$ over $\mathbb{C}(t)$ is one-dimensional. Since $\Delta(t)$ and $g(t)$ are both nonzero vectors in this kernel, we have $\Delta(t) = \varphi(t) g(t)$ for some nonzero rational function $\varphi(t)$. If we write $\varphi$ in lowest terms, its denominator divides every $g_k$. Because the $g_k$ have no common zero, this denominator is constant, so $\varphi$ is a polynomial. Finally, each term in $\det A_{\widehat k}(t)$ is a product of one entry from each row of $A(t)$, so its degree is at most $j_1 + \cdots +j_s$. Hence we obtain $$ d=\max_{0\le k\le s} \deg g_k \le \max_{0 \leq k \leq s}\deg \Delta_k \leq j_1+\cdots +j_s. $$
\end{proof}

Following Meylan \cite[\S 4]{Me06}, we obtain rows for $A(t)$ by differentiating \eqref{inc}. For a related use of tangential
derivatives in the reflection identity, see Kim--Zaitsev
\cite[\S 4.1]{KZ05}. Set
$$
H=\alpha^\perp,\qquad
L^\perp=\alpha^\perp\cap\beta^\perp,\qquad
e_0=(1,0,...,0).
$$

For each $t\in\mathbb{C}$, the hyperplane $(\alpha+t\beta)^\perp$
contains $L^\perp$. Since
$\langle \alpha+t\beta, \beta+\ov t e_0 \rangle_{1,n}=0$ and
$\langle \beta, \beta+\ov t e_0 \rangle_{1,n}=-1$, we have
$$
(\alpha+t\beta)^\perp=L^\perp\oplus\mathbb{C}(\beta+\ov t e_0).
$$
Thus, for $Y\in L^\perp$ and $\lambda,t\in\mathbb{C}$, it follows from the orthogonality
identity that
\begin{equation}\label{penid}
    \langle \w F(\alpha+t\beta), 
    \w F(Y+\lambda(\beta+\ov t e_0)) \rangle_{1,N}=0.
\end{equation}
Taking $\lambda=0$, we get that $\w F(Y)$ is orthogonal
to $E$. Denote by $D_U$ the directional derivative along $U$.
Fix $t$. For $j\geq 1$, we differentiate \eqref{penid} $j$ times with respect to $\bar\lambda$ at $\lambda=0$. We obtain
$R_j(t,Y)\w F(\alpha+t\beta)=0$, where
\begin{align}
    R_j(t,Y)Z
    &=\langle Z, D_{\beta+\ov t e_0}^{\,j}\w F(Y) \rangle_{1,N} \notag\\
    &=\sum_{i=0}^j\binom ji t^i
    \langle Z, D_\beta^{\,j-i}D_{e_0}^{\,i}\w F(Y) \rangle_{1,N}, \qquad Z\in E.\label{row}
\end{align}
In the chosen basis of $E$, $R_j(t,Y)$ is a polynomial row
of degree at most $j$. To apply Lemma~\ref{cramer}, we need
to choose $s$ such rows whose values at $t=0$ are linearly
independent.

\subsection{Moving a hyperplane}\label{pencil}

At $t=0$, the derivative in \eqref{row} is taken along $\beta$. For
$W\in H=L^\perp\oplus\mathbb{C}\beta$, write $W=Y+w\beta$ with
$Y\in L^\perp$ and $w=-\langle W, \beta\rangle_{1,n}$. Let
$$
V_H=\spn_{\mathbb{C}}\{\w F_0|_H,...,\w F_N|_H\}.
$$
Since $\w F(H)\subset\w F(\alpha)^\perp$,
we have $\dim V_H\leq N$. In these coordinates, each $p\in V_H$
has an expansion
\begin{equation}\label{expand}
    p(Y+w\beta)=\sum_{k=0}^d w^k p_k(Y).
\end{equation}
Let $V_{H,j}=\{p\in V_H:w^j\mid p\}$.
For $Z\in E$, set $p_Z(W)=\langle \w F(W), Z \rangle_{1,N}$.
Then $p_Z\in V_H$ and $p_Z$ vanishes on $L^\perp$.
By \eqref{row}, its expansion is
$$
p_Z(Y+w\beta)
=\sum_{j=1}^d \frac{w^j}{j!}\ov{R_j(0,Y)Z}.
$$
Thus $p_Z\in V_{H,i+1}$ if and only if $R_j(0,Y)Z=0$
for every $Y\in L^\perp$ and every $j$ with $1\leq j\leq i$.

The map $Z\mapsto p_Z$ is conjugate-linear from $E$ to $V_{H,1}$.
Since $\w F(H)\subset\w F(\alpha)^\perp$,
its kernel contains $\mathbb{C}\w F(\alpha)$. Conversely, if
$p_Z=0$ on $H$, by $L\subset H$, we know that $Z$ is orthogonal to $\w F(L)$. Thus $Z\in E\cap E^\perp$, and \eqref{rad}
gives
\begin{equation}\label{exact}
    p_Z=0\text{ on }H
    \quad\Longleftrightarrow\quad
    Z\in\mathbb{C}\w F(\alpha).
\end{equation}
Since $\dim E=s+1$, the image of this map has dimension $s$.
In particular, we have $\dim V_{H,1}\geq s$.

Among the nonzero forms in $V_H$, let $h$ be the largest order of vanishing along $L^\perp$. Then $V_{H,h+1}=\{0\}$.
Hence
\[
\bigcap_{j=1}^h\ \bigcap_{Y\in L^\perp}\ker R_j(0,Y)=\mathbb{C}\w F(\alpha).
\]
Therefore, we can  choose $s$ rows among $R_j(t,Y)$ that are linearly
independent at $t=0$. Each has degree at most $h$ in $t$. Hence it follows from
Lemma~\ref{cramer} that
\begin{equation}\label{sh}
    d\leq sh.
\end{equation}

For a vector space $K$, denote by $S_i(K)$  the space of
homogeneous forms of degree $i$ on $K$. If $K$ is a projective
linear space, we also use $S_i(K)$ for the corresponding space of
forms on its underlying vector space.

To estimate $h$, we move the hyperplane $L^\perp$ in $H$.
We may choose the tangent line in Section~\ref{line}, which satisfies
finitely many rank conditions that hold for a general flag
$L^\perp \subset H$. Indeed, every flag $L^\perp \subset H$ with
$e_0 \notin H$ can be written as
$$
H=(1,x)^\perp,\qquad L^\perp=H\cap(0,v)^\perp
$$
for some $x,v\in\mathbb{C}^n$ with $v \ne 0$. In local coordinates,
the minors are rational functions of $\bar {x}$ and $\bar {v}$.
After clearing denominators and taking complex conjugates, we get Zariski open conditions on $(x,v)$ through their nonvanishing.
Hence we can use the choice in Section~\ref{line}.
In particular, for each $1\leq j\leq d$, we choose the initial
flag so that the map
$$
S_{d-j}(H)\oplus\mathbb{C}^{N+1}\longrightarrow S_d(H),\qquad
(B,c_0,...,c_N)\longmapsto
w^jB+\sum_{k=0}^N c_k\w F_k|_H
$$
has maximal rank among all flags $L^\perp \subset H$. Here $w$
is a linear form on $H$ with kernel $L^\perp$.

Now fix $H$ and let $L^\perp$ vary among its hyperplanes.
Namely, we let $L$ vary among the lines through
$P=[\alpha]$, without requiring tangency at $P$. For each hyperplane, the image of the displayed
map contains $V_H$. Hence passing to the quotient by $V_H$ 
subtracts the same number $\dim V_H$ from the rank. It follows
that
$$
B\longmapsto w^jB\bmod V_H
$$
also has maximal rank at  $L^\perp$ among all
hyperplanes in $H$.

Let $C_j$ be the image of the map $p\mapsto p_j$ on $V_{H,j}$,
whose kernel is $V_{H,j+1}$. Then $C_0=V_H|_{L^\perp}$ and
\begin{equation}\label{sum}
	C_j\simeq V_{H,j}/V_{H,j+1},\qquad
	\dim V_H=\sum_{j=0}^h\dim C_j.
\end{equation}
The next lemma holds for any space of homogeneous forms of fixed degree and a general hyperplane. We use the differentiation argument of Wang--Yue--Zhou \cite[proof of Theorem~5.1]{WYZ26}.
For plane linear systems, see also \cite[Lemma~2.2]{HSY26}.

\begin{lemma}\label{moving}
    Let $1\leq j\leq h$ and $b\in C_j$. Then $ab\in C_{j-1}$
    for every linear form $a$ on $L^\perp$.
\end{lemma}

\begin{proof}

    Extend $a$ to $H=L^\perp\oplus\mathbb{C}\beta$ by setting $a(\beta)=0$.
    Choose $B\in S_{d-j}(H)$ such that $w^jB\in V_H$ and
    $B(Y,0)=b(Y)$. For $\epsilon\in\mathbb{C}$, consider the map
    $$
    M_\epsilon\colon S_{d-j}(H)\longrightarrow S_d(H)/V_H,
    \qquad Q\longmapsto (w+\epsilon a)^jQ\bmod V_H.
    $$
    Its entries are polynomials in $\epsilon$. By our choice of $L^\perp$, the rank of $M_\epsilon$ is maximal at $\epsilon=0$, so it remains constant near zero. Fix a maximal nonzero minor of $M_0$ and keep the free coordinates at their values in $B$; we can then solve $M_\epsilon B_\epsilon=0$ holomorphically near zero with $B_0=B$. Thus $p_\epsilon=(w+\epsilon a)^j B_\epsilon \in V_H$. If we differentiate with respect to $\epsilon$ at $\epsilon=0$, we obtain
$$
\dot p_0 = jw^{j-1}aB + w^j \dot B_0 \in V_{H,j-1}.
$$
The coefficient of $w^{j-1}$ here is $j\,a(Y)b(Y)$. Because $C_{j-1}$ is a vector space and $j\ne 0$, it follows that $ab\in C_{j-1}$.
 \end{proof}

Now we are in a position to prove Theorem \ref{large}.

\begin{proof}[Proof of Theorem~\ref{large}]
Write $UV$ for the span of all products $uv$ with $u\in U$
and $v\in V$. From
Lemma~\ref{moving}, it follows that
\begin{equation}\label{move}
	S_1(L^\perp)C_j\subset C_{j-1}\qquad(1\leq j\leq h).
\end{equation}
Fix a nonzero $b\in C_h$. By  repeatedly using \eqref{move}, we obtain $b\,S_{h-j}(L^\perp)\subset C_j$ for $0\leq j\leq h$. Since
multiplication by $b$ is injective and $\dim L^\perp=n-1$, it follows from
\eqref{sum} that
\begin{equation}\label{count}
	N\geq\dim V_H=\sum_{j=0}^h\dim C_j
	\geq\sum_{j=0}^h\binom{n-2+h-j}{n-2}
	=\binom{n-1+h}{n-1}.
\end{equation}
Hence
	$h^{n-1}\leq(h+1)\cdots(h+n-1)\leq(n-1)!\,N$. Together with
	\eqref{orth} and \eqref{sh}, we obtain
	$$
	d\leq sh\leq\frac{N-1}{n-1}\,\big((n-1)!\,N\big)^{1/(n-1)}.
	$$
\end{proof}

\subsection{Moving a line through a point}\label{movingline}

If $d=s$, the upper bound in Theorem~\ref{small} follows from
\eqref{orth}. Suppose $d>s$. Fix a general point $P=[\alpha]$
on a general line $L$ spanned by $\alpha,\beta$ and put
$H=\alpha^\perp$. We study how $E=E(\alpha,\beta)=\spn_{\mathbb{C}}\w F(L)$
varies as $L$ moves through $P$.

Consider all pairs $(A_0,A_1)$ of linear functionals on $\mathbb{C}^{N+1}$ satisfying
\begin{equation}\label{linear}
    (t_0A_0+t_1A_1)\w F(t_0\alpha+t_1\beta)=0
    \qquad\text{for all }t_0,t_1\in\mathbb{C}.
\end{equation}
Write $B=B(\alpha,\beta)=\bigcap\ker A_0$, where the intersection is taken over all such pairs.
Setting $(t_0,t_1)=(1,0)$ in \eqref{linear}, we get
$\w F(\alpha)\in B$. Also, every functional that
vanishes on $E$ satisfies \eqref{linear} with $A_1=0$.
It follows that
$$
\mathbb{C}\w F(\alpha)\subset B\subset E.
$$
If $\dim B=1$, then the restrictions $A_0|_E$ have a common
kernel of codimension $s$ in $E$. Hence we can choose $s$ pairs
such that the rows $(A_0+tA_1)|_E$ are linearly independent at
$t=0$. Since each row has degree at most $1$, it follows from
Lemma~\ref{cramer} that $d\leq s$, which contradicts the assumption that $d>s$. Thus $\dim B\geq 2$.

Comparing coefficients in \eqref{linear}, we obtain a linear system
whose entries are polynomials in $\alpha$ and $\beta$.
Near a general pair $(\alpha,\beta)$, by Gaussian elimination, there exists a basis of solutions with rational entries. By the first
components $A_0$ of these basis vectors, we obtain equations for $B$.
Applying Gaussian elimination to those equations, we reach a local
rational basis for $B$. If we set $A_1=0$ in the original system,
its solution space is the annihilator of $E$. The same argument
gives a local rational basis for this space.

\begin{lemma}\label{movingB}
    Let $(\alpha,\beta)$ be a general pair and let
    $\gamma\in\mathbb{C}^{n+1}$. If $Z(u)$ is holomorphic near $u=0$
    and $Z(u)\in B(\alpha,\beta+u\gamma)$, then
    $Z'(0)\in E(\alpha,\beta)$.
\end{lemma}
\begin{proof}
    Let $A$ be any linear functional vanishing on
    $E=E(\alpha,\beta)$. Using the local rational basis of the
    annihilator of $E$, we may extend $A$ to a holomorphic family
    $A(u,v)$, which vanishes on $E(\alpha-v \gamma, \beta+u \gamma)$
    and satisfies $A(0,0)=A$.
    
    For each fixed $t\in\mathbb{C}$, take $v=ut$. Then
    $$
    (\alpha-ut\gamma)+t(\beta+u\gamma)=\alpha+t\beta,
    $$
    so $A(u,ut)\w F(\alpha+t\beta)=0$. Differentiating
    with respect to $u$ at zero, we obtain
    $$
    \big(A_u(0,0)+tA_v(0,0)\big)
    \w F(\alpha+t\beta)=0.
    $$
    By homogeneity, this is \eqref{linear} with
    $A_0=A_u(0,0)$ and $A_1=A_v(0,0)$. Thus $A_u(0,0)$
    vanishes on $B(\alpha,\beta)$.
    
    Since $Z(u)\in B(\alpha,\beta+u\gamma)
    \subset E(\alpha,\beta+u\gamma)$, we have $A(u,0)Z(u)=0$.
    Differentiating at $u=0$, we obtain
    $$
    A Z'(0)=-A_u(0,0)Z(0)=0.
    $$
    This holds for every linear functional $A$ vanishing on $E$.
    Thus we have $Z'(0)\in E$.
\end{proof}

Kim--Zaitsev \cite[(7.9)]{KZ13}, \cite[(6.11)]{KZ15} show that
the derivatives of certain frame vectors lie in their own span.
It follows that this span is fixed. In Lemma~\ref{movingB}, we
differentiate vectors in $B$ and obtain vectors in $E$.

We now vary $L$ through $P$ in $n-1$ directions and compare the resulting classes in $E/B$. On $H=\alpha^\perp$, we set
$$
w(W)=-\langle W, \beta \rangle_{1,n},\qquad 
p_Z(W)=\langle \w F(W), Z \rangle_{1,N},\qquad Z\in E.
$$
By orthogonality, $p_Z$ vanishes on $L^\perp$ and is divisible by $w$. Besides, we have $p_{\w F(\alpha)}=0$ on $H$. Thus the conjugate-linear map $Z \mapsto p_Z$ has rank at most $s$. At the tangent pair chosen in Section~\ref{reflection}, the rank is exactly $s$ by \eqref{exact} .

Next we choose fixed linear forms $\eta_1,...,\eta_{n-1}$ on $\mathbb{C}^{n+1}$ so that $w,\eta_1,...,\eta_{n-1}$ are coordinates on $H$ at that pair. They still form a coordinate system on $H$ for $(\alpha,\beta)$ close to that pair. If $Z$ has rational entries in $\alpha$ and $\beta$, then the coefficients of $p_Z$ in these coordinates are rational in $\bar\alpha$ and $\bar\beta$. Write $c_k$ for the columns of $M(\alpha,\beta)$. Since the $c_k$ span $E$, the polynomials $p_{c_k}$ have a coefficient matrix of rank $s$ at the tangent pair, so some $s\times s$ minor does not vanish there. The same minor is nonzero for a general pair, which gives $\operatorname{rank}(Z\mapsto p_Z)=s$ for $L$. Then the kernel has dimension one and contains $\mathbb{C}\w F(\alpha)$, so \eqref{exact} also holds for $L$.

Because $\dim B \ge 2$, we can use \eqref{exact} to pick a vector $Z\in B$ with $p_Z\ne 0$. Take $Z$ for which $p_Z$ vanishes to the lowest possible order along $L^\perp$, and write
$$
p_Z = w^e G,\qquad G|_{L^\perp}\ne 0.
$$
By fixing a local rational basis of $B$, $e$ is just the lowest power of $w$ with a nonzero coefficient among the resulting polynomials. Each of these coefficients is rational in $\bar\alpha,\bar\beta$, so $e$ does not vary near a general pair.

For each $i$, choose $\gamma_i$ such that $\eta_i(W)=-\langle W, \gamma_i \rangle_{1,n}$. When perturbing $\beta$ to $\beta+u\gamma_i$, the defining equation of $L^\perp$ in $H$ shifts from $w=0$ to $w+\ov u\eta_i=0$. We can extend $Z$ to a holomorphic family $Z(u)\in B(\alpha,\beta+u\gamma_i)$ with $Z(0)=Z$. Since $e$ is minimal, we have
$$
p_{Z(u)} = (w+\ov u\eta_i)^e G_u,\qquad G_0=G.
$$
As polynomials in $w$, $G_u$ is the quotient of $p_{Z(u)}$ by $(w+\ov u\eta_i)^e$, so its coefficients depend antiholomorphically on $u$.

By Lemma~\ref{movingB}, $Z_i:=Z'(0)\in E$. Differentiating with respect to $\ov u$ at $u=0$, we get
\begin{equation}\label{lead}
    p_{Z_i}
    =\left.\frac{\partial p_{Z(u)}}{\partial\ov u}\right|_{u=0}
    \equiv e w^{e-1}\eta_i G\pmod{w^e}.
\end{equation}
Because $\eta_i G$ does not vanish identically on $L^\perp$, the order of $p_{Z_i}$ along $L^\perp$ is $e-1$. Since $Z_i\in E$, the form $p_{Z_i}$ is divisible by $w$, which gives $e\ge 2$.

Now suppose that $\sum_i c_i Z_i\in B$. Then $w^e$ divides
$\sum_i\bar c_i p_{Z_i}$. Hence its coefficient
of $w^{e-1}$ is zero. By \eqref{lead}, this means that
$$
\big(\sum_i\bar c_i \eta_i\big)G
$$
vanishes identically on $L^\perp$. 
Since $G|_{L^\perp}\ne0$
and the restrictions of the $\eta_i$ form a basis of
$S_1(L^\perp)$, all the $c_i$ vanish. Thus the classes of
$Z_1,...,Z_{n-1}$ are linearly independent in $E/B$, and
\begin{equation}\label{diff}
    s+1=\dim E\geq\dim B+n-1\geq n+1.
\end{equation}
 
\subsection{Two orthogonal lines}\label{pairsec}

It remains to rule out the case $s=n$ when $d>s$.
\begin{lemma}\label{critical}
    Suppose $d>s=n$. For a general line $L\subset\mathbb{P}^n$,
    there exists a nonzero form $b\in S_{d-2}(L^\perp)$ such that
    \begin{equation}\label{firstco}
        \spn_{\mathbb{C}}\{M_F(\cdot,\ov T)|_{L^\perp}:T\in L\}
        =b\,S_1(L^\perp).
    \end{equation}
\end{lemma} 
\begin{proof}
Choose a general point $P=[\alpha]$ on $L$ and use the notation
of Section~\ref{movingline}. For $T=t_0\alpha+t_1\beta$ and
$W\in H$, it follows from \eqref{inc} that
$$
p_{\w F(T)}(W)=-\ov t_1 w(W)M_F(W,\ov T).
$$
The vectors $\w F(T)$ with $t_1\ne 0$ still span $E$.
Likewise, restricting to $t_1\ne 0$, the span on the
left-hand side of \eqref{firstco} stays unchanged. Once we divide by $w$ and restrict to $L^\perp$, this span becomes the space of $w$-coefficients of the forms $p_Z$ with $Z\in E$:
$$
\spn_{\mathbb{C}}\{M_F(\cdot,\ov T)|_{L^\perp}:T\in L\} =\{(p_Z/w)|_{L^\perp}:Z \in E\}.
$$
When $s=n$, equality holds in \eqref{diff}. Then $\dim B=2$, and $\w F(\alpha), Z, Z_1, \dots, Z_{n-1}$ give a basis for $E$. Neither of the first two vectors produces a linear term in $w$, since $p_{\w F(\alpha)}=0$ while $p_Z=w^e G$ with $e\geq 2$. From \eqref{lead}, each $p_{Z_i}$ has order $e-1$ in $w$. Hence we only need some $Z'\in E$ whose form $p_{Z'}$ has a nonzero $w$-coefficient. That will force $e=2$.

The locus of lines where $M_F$ vanishes identically on $L^\perp \times \ov L$ is Zariski closed. To be more precise, in local bases on the two factors, its entries depend rationally on $\bar \alpha$ and $\bar \beta$. We only need one tangent line where this restriction is nonzero. Along a general line, $F$ is nonconstant, which implies that $\w F(\alpha)$ and $D_\beta \w F(\alpha)$ are linearly independent for a general pair $(\alpha,\beta)$. As in Section~\ref{line}, we pick $\alpha=(1,x)$ and $\beta=(0,v)$ from a unitary frame so that these two vectors remain linearly independent at the tangency point. With this choice, we get 
$$
\langle \alpha+t\beta, \alpha+u\beta \rangle_{1,n}=-t\ov u.
$$
Comparing the coefficients of $t\overline{u}$ on both sides of \eqref{inc}, we obtain 
$$
-M_F(\alpha,\bar\alpha) =\langle{D_\beta\w F(\alpha)},{D_\beta\w F(\alpha)}\rangle_{1,N}<0.
$$

Since the induced form on $E/\mathbb{C}\w F(\alpha)$ is negative definite and $D_\beta\w F(\alpha)$ represents a nonzero class in the quotient, the strict inequality holds here. Notice that $\alpha\in L^\perp$ and $[\alpha]\in L$. Thus $M_F$ is nonzero on $L^\perp\times \ov{L}$ for this tangent line. The same holds on a general line, so $e=2$. By \eqref{lead}, we have
$$
(p_{Z_i}/w)|_{L^\perp} =2(\eta_i|_{L^\perp}) (G|_{L^\perp}).
$$
The restrictions $\eta_i|_{L^\perp}$ form a basis of $S_1(L^\perp)$. Hence these linear coefficients span $b\,S_1(L^\perp)$, where $b=G|_{L^\perp}\ne 0$. This proves \eqref{firstco}.
\end{proof}

We continue to assume $d>s=n$ and take $L$ general. For $Y\in L^\perp$ and $T\in L$, define $f_Y(T)=M_F(T,\ov{Y})$. By \eqref{inc}, $M_F$ is Hermitian. The coefficient matrices of its restrictions to $L\times \ov{L^\perp}$ and $L^\perp \times \ov{L}$ are conjugate transposes of each other and hence have the same rank. In both cases, point evaluations span the dual of the corresponding space of forms. Thus this common rank is simply the dimension of the span of the forms in the first variable as the second variable varies.
Then by Lemma~\ref{critical}, we have
\begin{equation}\label{dualrank}
\dim \spn_{\mathbb{C}}\{f_Y:Y\in L^\perp\} =\dim \big(b\,S_1(L^\perp)\big) =n-1.
\end{equation}

Denote by $\mathcal{W}$ the nonempty Zariski open set of lines produced by Lemma~\ref{critical}. The rank conditions in its proof cut out a nonempty Zariski open set of linearly independent pairs $(\alpha,\beta)$. The projection sending each pair to the line it spans is open.
 When $n\geq 4$, a general $(n-2)$-plane $K$ contains at least one line from $\mathcal W$. Indeed, the incidence space of pairs $(L',K)$ with $L'\subset K$ projects onto the space of $(n-2)$-planes as a local product, so this projection is open. For any such $K$, the lines in $K$ belonging to $\mathcal{W}$ form a nonempty Zariski open subset.

In Pl\"ucker coordinates, the map $L\mapsto\mathbb{P}(L^\perp)$ acts as a linear isomorphism composed with complex conjugation. Hence $\mathbb{P}(L^\perp)$ is general whenever $L$ is. Choose a general line $L'\subset\mathbb{P}(L^\perp)$ and apply
Lemma~\ref{critical} to both $L$ and $L'$. When $n=3$, we simply set $L'=\mathbb{P}(L^\perp)$, which is already a general line. Since $L\subset(L')^\perp$, we may restrict \eqref{firstco} for $L'$ to $L$. Every linear form on $L$ extends to
$(L')^\perp$, so we get 
\begin{equation}\label{twoforms}
    \spn_{\mathbb{C}}\{f_Y:Y\in L'\}=q_{L'}S_1(L),
\end{equation}
where $q_{L'}=b'|_L$ and $b'$ is the form given by
Lemma~\ref{critical} for $L'$. The restriction $q_{L'}$
may vanish identically.

Fix a general $Y_0\in L^\perp$ with $f_{Y_0}\ne0$.
For $Y$ in a nonempty Zariski open subset of $L^\perp$,
the line $L'$ spanned by $Y_0$ and $Y$ satisfies
\eqref{twoforms}. In particular, both $f_{Y_0}$ and $f_Y$
belong to $q_{L'} S_1(L)$. Thus $q_{L'}$ is a nonzero divisor
of the fixed binary form $f_{Y_0}$. Up to a nonzero scalar,
$f_{Y_0}$ has only finitely many divisors, so only finitely
many spaces $q_{L'}S_1(L)$ can occur.
   
The map $\ov Y \mapsto f_Y$ is polynomial, which implies that the Zariski
closure of its image is irreducible. For general $Y$, the
form $f_Y$ lies in one of the finitely many spaces above.
Their union is Zariski closed and hence contains the entire
image closure. Since the closure is irreducible, it must be contained in one of these spaces, which we denote by $qS_1(L)$,
where $0\ne q\in S_{d-2}(L)$.
By \eqref{dualrank}, we have
$$
2\leq n-1=\dim \spn_{\mathbb C} \{f_Y:Y\in L^\perp\}\leq \dim qS_1(L)=2.
$$
Thus $n=3$, and
$$
\spn_{\mathbb C}\{f_Y:Y \in L^\perp\}=qS_1(L).
$$
For $T \in L$ and $Y \in L^\perp$, we have $\langle T,Y \rangle_{1,n}=0$. Differentiating \eqref{inc} in $\ov Y$ along $\ov U$, we obtain
$$
\langle \w F(T), D_U \w F(Y) \rangle_{1,N}
=\langle T, U \rangle_{1,n} f_Y(T).
$$
For fixed $U$ and $Y$, the left-hand side is a linear combination of the components of $\w F|_L$. As $U$ varies over
$\mathbb{C}^{n+1}$, the forms 
$\langle \cdot, U \rangle_{1,n}|_L$ span $S_1(L)$.
The forms $f_Y$ with $Y\in L^\perp$ span $qS_1(L)$. Since
products of linear forms span $S_2(L)$, we have
\begin{equation}\label{quad}
    qS_2(L)\subset\spn_{\mathbb{C}}\{\w F_0|_L,...,\w F_N|_L\}.
\end{equation}
We will apply the following lemma to the zeros of $q$.

\begin{lemma}\label{separate}
For $n\ge 3$, the restriction of $F$ to a general line $L\subset \mathbb{P}^n$ is an injective immersion.
\end{lemma}

\begin{proof}
Let $\Omega=\mathbb{P}^n\setminus\{\w F=0\}$. For $[a]\in F(\Omega)$, set $Q_a(Z)=\langle \w F(Z), a\rangle_{1,N}$. Suppose $Q_a\equiv 0$. Since $[a]\in F(\Omega)$, we have $\langle a, a\rangle_{1,N}=0$. On the other hand, $a$ is orthogonal to a positive vector
$\w F(1,z)$ with $z\in\mathbb B^n$. The orthogonal complement of a positive vector is negative definite, so $\langle a, a\rangle_{1,N}<0$, a contradiction.

Now let $[W]\in\Omega$ with $F([W])=[a]$. By \eqref{inc}, $Q_a$ vanishes on $W^\perp$. Hence $\langle \cdot, W\rangle_{1,n}$ divides $Q_a$. Distinct points in the fiber determine distinct hyperplanes, whose defining linear forms are pairwise non-proportional. Since $Q_a$ is nonzero of degree $d$, the fiber has at most $d$ points.

Let
$$
D=\{(x,y)\in\Omega\times\Omega : x\ne y,\ F(x)=F(y)\}.
$$
Each fiber of $(x,y) \mapsto x$ has at most $d-1$ points, so $\dim D \leq n$. Each pair $(x,y) \in D$ determines a line $\ov{xy}$. Therefore these lines form a family of dimension at most $n$ in $\mathbb{G}(1,n)$.

For $0 \leq i<n$, set
$$
\Omega_i=\{x \in \Omega : \text{rank } dF_x=i\}.
$$
We next show that $\dim \Omega_i \leq i$. Let $X$ be an irreducible component of $\Omega_i$. On the smooth locus of $X$, the restriction of $F$ has rank at most $i$. 
This rank is constant near a point $x_0$ where it is maximal. If $\dim X > i$, then by the constant rank theorem, the fiber of $F|_X$ through $x_0$ has positive dimension. That cannot happen, since $F$ has finite fibers.

For $x \in \Omega_i$, the lines $L$ through $x$ satisfy $T_x L \subset \ker dF_x$ if and only if their tangent direction lies in $\mathbb{P}(\text{ker } dF_x)$, which has dimension $n-i-1$. Together with $\dim \Omega_i \leq i$, this shows that all such lines form a family of dimension at most $i+(n-i-1)=n-1$.

For $n \geq 3$, we have $\dim \mathbb{G}(1,n)=2n-2>n$. Hence a general line $L$ lies in neither of the two families above. It also misses the base locus of $F$, which has codimension at least two. Therefore $F|_L$ is injective and its differential vanishes nowhere on $L$.
\end{proof}

\begin{proof}[Proof of Theorem~\ref{small}]
Suppose $d>s$. By \eqref{diff}, we have $s\geq n$. If $s=n$, the preceding argument shows that $n=3$ and that \eqref{quad} holds for a general line $L\subset\mathbb P^3$. The restricted components of $\w F$ span a 4-dimensional space containing the 3-dimensional subspace $q S_2(L)$. Hence we can choose a form $p\in S_d(L)$ such that $qt_0^2, qt_0t_1, qt_1^2, p$ form a basis of this space. In the corresponding homogeneous coordinates on $\mathbb P(E)\cong\mathbb P^3$, the restriction $F|_L$ is
$$
[t_0:t_1]\longmapsto
[qt_0^2:qt_0t_1:qt_1^2:p].
$$
Since $L$ avoids the base locus, $p$ is nonzero at every zero of $q$. Thus all zeros of $q$ map to $[0:0:0:1]$.
By Lemma~\ref{separate}, $F|_L$ is an injective immersion, so $q$ has at most one zero. In the affine chart where $p\ne0$, the first three coordinates are multiples of $q/p$. Hence the differential of $F|_L$ vanishes at any multiple zero of $q$. Since $F|_L$ is an immersion, every zero of $q$ must be simple. It follows that $\deg q\leq1$, which contradicts $\deg q=d-2\geq2$. Therefore $s\geq n+1$ whenever $d>s$.
   
Choose a tangent line $L$ at $P$ as in Section~\ref{pencil}.
By \eqref{sh}, we have $s<d\leq sh$, and thus $h\geq2$.
By the definition of $h$, we have $C_h \ne \{0\}$. 
It follows from \eqref{move} that $S_{h-2}(L^\perp) C_h \subset C_2$.
Hence $C_2 \ne \{0\}$, and we choose a nonzero $b\in C_2$.

From $\dim V_H \leq N$ and $\dim V_{H,1}\geq s$, we obtain
\begin{equation}\label{equalrank}
    \dim C_0=\dim V_H-\dim V_{H,1}\leq N-s.
\end{equation}
By Lemma~\ref{lines}, if the
lines span an $(n-2)$-plane, the joint restriction to $n-2$ general
lines through a common point has rank $1+(n-2)s$ . 
We can choose the tangent line $L$ so that the same rank is attained by lines in $\mathbb P(L^\perp)$.

Indeed, for a general $(n-1)$-dimensional subspace $K\subset\mathbb C^{n+1}$, choose a basis of $K$ that depends
rationally on $K$. In this basis, a minor of the stated rank is a polynomial in the coordinates of the vectors defining the lines in $K$. The coefficients of this polynomial are rational functions of $K$, and at least one of them is not identically zero. By Section~\ref{pencil}, we can choose the tangent line $L$ so that this coefficient is nonzero at $K=L^\perp$. Thus the minor is nonzero for a general choice of the lines in $\mathbb P(L^\perp)$.
  
Choose a basis $u_0,...,u_{n-2}$ of $L^\perp$ so that the
joint restriction to the lines $M_i=\spn_{\mathbb{C}}\{u_0,u_i\}$,
$1\leq i\leq n-2$, has rank $1+(n-2)s$.
Since $C_0=V_H|_{L^\perp}$, the map
$$
R\colon C_0\longrightarrow\bigoplus_{i=1}^{n-2} S_d(M_i),
\qquad p\longmapsto (p|_{M_i})_{i=1}^{n-2},
$$
also has rank $1+(n-2)s$.

Let $y_0,...,y_{n-2}$ be the basis dual to
$u_0,...,u_{n-2}$. For $1\leq i<j\leq n-2$, applying
 \eqref{move} twice, we get $y_i y_j b\in C_0$.
On each $M_k$, at least one of $y_i$ and $y_j$ vanishes
identically, so $y_i y_j b\in\ker R$. The monomials $y_i y_j$
are linearly independent, and multiplication by $b\ne0$
preserves their independence. Using the rank of $R$ and
\eqref{equalrank}, we obtain
$$
\binom{n-2}{2}\leq\dim\ker R
=\dim C_0-1-(n-2)s
\leq N-1-(n-1)s.
$$
Since $s\geq n+1$, we have
$$
N\geq 1+(n-1)s+\binom{n-2}{2}
\geq n^2+\binom{n-2}{2}.
$$
This contradicts the hypothesis on $N$. Hence $d=s$, and by \eqref{orth}, we get $(n-1)d+1\leq N$.

To see that the bound is sharp, take 
$d=\floor{\frac{N-1}{n-1}}$ and consider the Whitney map
$$
W_d(z,w)=\big((w^jz)_{j=0}^{d-1},w^d\big),
\qquad (z,w)\in\mathbb{C}^{n-1}\times\mathbb{C}.
$$
Since
$$
1-\norm{W_d(z,w)}^2
=(1-\norm z^2-|w|^2)\sum_{j=0}^{d-1}|w|^{2j},
$$
$W_d$ is a proper polynomial map from $\mathbb{B}^n$ to 
$\mathbb{B}^{(n-1)d+1}$.
Adding zero components if necessary, we obtain a proper polynomial map to $\mathbb{B}^N$ of degree $d$.
\end{proof}

For maps from $\mathbb{B}^3$ to $\mathbb{B}^9$, we have $4\leq D_3(9)\leq5$.
The map $W_4$ gives the lower bound. To prove the upper bound,
suppose $d>4$. By \eqref{orth}, $s\leq4<d$, and the preceding
argument gives $s\geq n+1=4$. Thus $s=4$.

In this case $M_1=L^\perp$, so $R$ is the inclusion of $C_0$
in $S_d(L^\perp)$. Hence $\dim C_0=\operatorname{rank}R=5$.
Since $\dim V_H\leq9$, $\dim V_{H,1}\geq4$, and
$\dim C_0=\dim V_H-\dim V_{H,1}$, we have $\dim V_{H,1}=4$.
It follows from \eqref{sh} and \eqref{count} that
$$
4<d\leq4h,\qquad \binom{h+2}{2}\leq9.
$$
Thus $h=2$, so $V_{H,3}=0$ and $V_{H,2}\simeq C_2\ne0$.
   
Now we claim that $\dim C_2=1$. If $\dim C_2\geq2$, fix a point
$q\in\mathbb{P}(L^\perp)$ and choose nonzero forms $b_1,b_2\in C_2$
with vanishing orders $k_1<k_2$ at $q$. Starting with two
independent forms, we can achieve this by cancelling the
leading term if their orders agree. Choose linear forms
$\ell_0,\ell_1$ with $\ell_0(q) \ne0$ and $\ell_1$ vanishing
simply at $q$. By \eqref{move}, the forms
$$
\ell_0b_1,\ \ell_0b_2,\ \ell_1b_2\in C_1.
$$
Their vanishing orders at $q$ are
$k_1,k_2,k_2+1$, respectively, hence they are linearly independent.
It follows that
$$
\dim V_{H,1}=\dim C_1+\dim C_2\geq5,
$$
contrary to $\dim V_{H,1}=4$. 

Thus $\dim V_{H,2}=\dim C_2=1$. By Section~\ref{pencil},
the common kernel of the rows $R_1(0,Y)$ is the preimage
of $V_{H,2}$ under $Z \mapsto p_Z$. Since this map has a
one-dimensional kernel by \eqref{exact}, the preimage has
dimension at most two. As $\dim E=5$, we can choose three
rows of order one that are linearly independent at $t=0$.

The rows of orders one and two together have rank four at
$t=0$, so we can add a fourth independent row of order at
most two. Now it follows from Lemma~\ref{cramer} that
$d\leq 1+1+1+2=5.$

\section{Polynomial embeddings of high degree}\label{examples}

We use Grundmeier's cancellation argument \cite[\S 4, (7)--(8)]{Gr26} in the multiplier framework of Gao--Ng~\cite[\S 3]{GN18} to prove Theorem~\ref{lower}. We first write it in homogeneous coordinates $Z=(Z_0,z)$, where $z\in\mathbb{C}^n$.

\begin{lemma}\label{cancel}
Let $T(Z)$ be an $m \times r$ matrix of homogeneous polynomials of degree $l \ge 1$, with $m \ge r \ge 1$ and $T(1, 0) = 0$. Suppose there is an $r \times r$ polynomial matrix $Q$ of bidegree $(l-1, l-1)$ in $(Z, \ov{W})$ such that
$$
(Z_{0}\ov{W_{0}})^{l} I_{r} - T(W)^{*} T(Z) = \langle Z, W \rangle_{1,n} Q(Z, \ov{W}).
$$
Assume that the first $r$ rows of $T$ form a lower triangular matrix with no diagonal entry divisible by $Z_{0}$, and define $\beta = (\beta_{1}, \dots, \beta_{r})^{T}$ inductively by
$$
\beta_{1} = Z_{0}^{(r-1)l}, \qquad Z_{0}^{l} \beta_{i+1} = \sum_{j=1}^{i} T_{ij}(Z)\beta_{j} \quad (1 \le i < r).
$$
Then the $\beta_{i}$ are homogeneous polynomials of degree $(r-1)l$. Setting $u = T\beta$ and $N = m - r + 1$, the vector
$$
\tilde{f}(Z) = \big(Z_{0}^{rl}, u_{r}(Z), \dots, u_{m}(Z)\big)
$$
is a reduced lift of a proper polynomial map $f: \mathbb{B}^{n} \to \mathbb{B}^{N}$ of degree $rl$ fixing the origin, with multiplier
$$
M_{f}(Z, \ov{W}) = \beta(W)^{*} Q(Z, \ov{W}) \beta(Z).
$$
\end{lemma}

\begin{proof}
We show by induction that $\beta_i$ is homogeneous of degree $(r-1)l$ and 
$Z_0^{(r-i)l} \mid \beta_i$, $Z_0^{(r-i)l+1} \nmid \beta_i.$

This holds for $\beta_1$. Suppose it holds for $\beta_1,\dots,\beta_i$. Since $Z_0 \nmid T_{ii}$, we have
$Z_0^{(r-i)l} \mid T_{ii}\beta_i $ and $Z_0^{(r-i)l+1} \nmid T_{ii}\beta_i$.
For $j<i$, $Z_0^{(r-i)l+1}$ divides $T_{ij}\beta_j$. Thus the highest power of $Z_0$ dividing $u_i$ is $Z_0^{(r-i)l}$. For $i<r$, dividing $u_i$ by $Z_0^l$ gives the assertion for $\beta_{i+1}$. For $i=r$, we get $Z_0\nmid u_r$, so the lift $\tilde f$ is reduced.

Next, since $u_i = Z_0^{l} \beta_{i+1}$ for $1 \le i < r$, we have

$$\sum_{i=1}^{r-1} \ov{u_i(W)} u_i(Z) = (Z_0\ov{W_0})^{l} \sum_{i=2}^r \ov{\beta_i(W)} \beta_i(Z).$$
These terms cancel in $(Z_0\ov{W_0})^{l} \beta(W)^*\beta(Z) - u(W)^*u(Z)$, so we obtain

$$\begin{aligned} \langle \tilde{f}(Z), \tilde{f}(W) \rangle_{1,N} &= \beta(W)^* \big((Z_0\ov{W_0})^{l} I_r - T(W)^* T(Z)\big) \beta(Z) \\ &= \langle Z, W \rangle_{1,n} \beta(W)^* Q(Z, \ov{W}) \beta(Z). \end{aligned}$$
By \eqref{inc}, we get $M_f(Z, \ov{W}) = \beta(W)^* Q(Z, \ov{W}) \beta(Z)$. For $Z_0 = 1$, $T(1, 0) = 0$ implies $f(0) = 0$. On the null cone, we set $W = Z$ and get $\Vert{}f(z)\Vert{} = 1$ for $\Vert{}z\Vert{} = 1$. By the maximum principle, $f$ is proper.
\end{proof}

Now fix $r, l$ and set $q = \langle z, w \rangle$. For $Z_0 = W_0 = 1$, the matrix identity in Lemma~\ref{cancel} is equivalent to
$$
T(1,w)^* T(1,z) \equiv I_r \pmod{1 - q}
$$
in $\mathbb{C}[z, \ov{w}]$. Indeed, the quotient $(I_r - T(1,w)^* T(1,z))/(1 - q)$ has degree at most $l - 1$ in $z$ and $\ov{w}$, and we obtain $Q(Z, \ov{W})$ by homogenizing it to bidegree $(l-1, l-1)$.

Now we claim that this congruence holds whenever $T(1,z)^* T(1,z) = I_r$ for all $z \in \mathbb{C}^n$ with $\|z\| = 1$. Let $P(z, \ov{z})$ be any entry of $I_r - T(1,z)^* T(1,z)$, and write $z_1 = x_1 + i y_1$ with $x_1, y_1 \in \mathbb{R}$. Since $1 - \|z\|^2$ is quadratic in $x_1$ with leading coefficient $-1$, we can divide $P(z, \ov{z})$ by $1 - \|z\|^2$ as a polynomial in $x_1$ and get
$$
P(z, \ov{z}) = (1 - \|z\|^2) S(z, \ov{z}) + r_1 x_1 + r_0,
$$
where $r_0$ and $r_1$ are polynomials independent of $x_1$. For any point with $y_1^2 + \sum_{j=2}^n |z_j|^2 < 1$, we have two distinct real values $x_1 =\pm\sqrt{1 - y_1^2 - \sum_{j=2}^n |z_j|^2}$ on the unit sphere $\|z\| = 1$. At both points, $P(z,\ov{z})=0$, so $r_1x_1+r_0=0$ for both values of $x_1$. Since $r_0$ and $r_1$ are independent of $x_1$, we have $r_0=r_1=0$.
Thus $r_0$ and $r_1$ vanish on a nonempty open set, and hence are identically zero. Therefore $P(z, \ov{z}) = (1 - \|z\|^2) S(z, \ov{z})$ in $\mathbb{C}[z, \ov{z}]$. By polarization, we obtain
$P(z,\ov{w})=(1-q)S(z,\ov{w}).$
It follows that
$T(1,w)^*T(1,z)\equiv I_r \pmod{1-q}.$

Let $W_j$ be the space of homogeneous degree-$j$ polynomials in $X_1, \dots, X_n$ with orthonormal basis $e_\gamma = \sqrt{j!/\gamma!}\, X^\gamma$ ($\vert{}\gamma\vert{} = j$). We have $\dim W_j = \binom{n+j-1}{j}$. Set $\zeta_z = \sum_{k=1}^n z_k X_k$. By the multinomial formula, for $f \in W_j$ we have

$$\langle f, \zeta_z^j \rangle_{W_j} = f(\ov{z}), \qquad \langle \zeta_z^j, \zeta_w^j \rangle_{W_j} = \langle z, w \rangle^j.$$
Thus $\{\zeta_z^j\}$ spans $W_j$. For $U \in U(n)$, we have $\zeta_z(U^T X) = \zeta_{Uz}(X)$, so $f(X) \mapsto f(U^T X)$ is unitary on $W_j$.

Fix integers $l>a\geq1$ and take $r=\dim W_a$. Write
$\zeta=\zeta_z$ and let
$$
B_i(z)\colon W_a\longrightarrow W_{a+i},\qquad
b\longmapsto\zeta^i b,\qquad i\geq0.
$$
We use the same notation for the matrix of $B_i(z)$ in these bases. The highest degree block in $T(1,z)$ will be a
multiple of $B_l(z)$.

Grundmeier \cite[Theorem~2 and (6)]{Gr26} used $B_l(z)$ to
construct a proper polynomial map fixing the origin with linearly independent components, degree $rl$ and target dimension
$$
\dim W_{a+l}+r^2-\dim W_{2a}-r+1.
$$

In \cite[(7)--(8)]{Gr26} the other terms in the sum of squares
come from polynomials of degree $a$ in $z$ before substitution.
We use orthogonal projections to get terms of degrees $1,...,a$.
For fixed $n\geq3$ this reduces the number of additional rows
from order $a^{2n-2}$ to order $a^n$. For $n=2$ both counts
have order $a^2$.

Fix $z \in \mathbb{C}^n$ with $\Vert{}z\Vert{} = 1$ and $b \in W_a$, and set $A_i = \Vert{}B_i(z)b\Vert{}^2$. Choose unitary coordinates with $z = \delta_1 = (1, 0, \dots, 0)$ and write $b = \sum_{\vert{}\gamma\vert{}=a} b_\gamma e_\gamma$. The terms $B_i(z)e_\gamma = X_1^i e_\gamma$ are orthogonal in $W_{a+i}$ with $\binom{a+i}{a}\Vert{}X_1^i e_\gamma\Vert{}^2 = \binom{\gamma_1 + i}{\gamma_1}$, so we get
\begin{equation}\label{poly}
	p(i)=\binom{a+i}{a}A_i
	=\sum_{|\gamma|=a}|b_\gamma|^2\binom{\gamma_1+i}{\gamma_1},
	\qquad i\geq0.
\end{equation}
Since $\gamma_1 \le a$, we have $\deg p \le a$.

To write $A_{i-1}-A_i$ as a squared norm, we consider the map
$$
\mu_k\colon W_{k-1}^{\,n}\longrightarrow W_k,\qquad
(f_1,...,f_n)\longmapsto \sum_{j=1}^n X_j f_j,\qquad k\geq1,
$$
where $W_{k-1}^n$ is the orthogonal sum of $n$ copies of $W_{k-1}$. From $\langle f, \zeta_w^j \rangle_{W_j} = f(\bar{w})$, we get
$$\mu_k^* \zeta_w^k = (w_1 \zeta_w^{k-1}, \dots, w_n \zeta_w^{k-1}), \qquad w \in \mathbb{C}^n .$$

Since the powers $\zeta_w^k$ span $W_k$, we obtain
$$
\mu_k^*g=\frac1k\left(\frac{\partial g}{\partial X_1},...,
\frac{\partial g}{\partial X_n}\right).
$$
By Euler's identity, we have $\mu_k \mu_k^* = I$, which implies $\mu_k^*$ is an isometry. For $1\leq i\leq a$ put $k=a+i$ and let $H_i(z)b$
be the orthogonal projection of
$$
v=(z_1\zeta^{i-1}b,...,z_n\zeta^{i-1}b)\in W_{k-1}^{\,n}
$$
onto $\ker\mu_k$. Since $\mu_k v=\zeta^i b$, the orthogonal
decomposition of $v$ is
$$
v=\mu_k^*(\zeta^i b)+H_i(z)b.
$$
Taking squared norms and using $\norm z=1$, we get
$$
\norm{H_i(z)b}^2=\norm v^2-\norm{\zeta^i b}^2=A_{i-1}-A_i.
$$
\begingroup\emergencystretch=2em
In an orthonormal basis of $\ker \mu_k$, the operator $H_i(z)$ has a matrix with $\dim \ker \mu_k = n \dim W_{k-1} - \dim W_k$ rows, whose entries are homogeneous polynomials of degree $i$ in $z$.

\endgroup
Finally, we set $E_i = A_{i-1} - A_i$ for $1 \le i \le a$ and $E_{a+1} = A_a$, so that $A_j = \sum_{i=j+1}^{a+1} E_i$ for $0 \le j \le a$. Since $\deg p \le a$, we apply Lagrange interpolation to $p$ at $0, 1, \dots, a$ and obtain
$$
\binom{a+l}{a}A_l
=\sum_{j=0}^a\binom{a+j}{a} A_j
\prod_{\substack{0\leq k\leq a\\ k\ne j}}\frac{l-k}{j-k}.
$$
Substituting $A_j=\sum_{i=j+1}^{a+1}E_i$ into the above
formula, we obtain
$A_l=\sum_{i=1}^{a+1}q_iE_i$, where $q_i$ are real constants
depending only on $a$ and $l$. 
Choose $\epsilon>0$ sufficiently small so that
$w_i:=1-\epsilon q_i>0$ for all $1\leq i\leq a+1$.
Since $\norm b^2=A_0=\sum_{i=1}^{a+1}E_i$, we have
$$
\norm b^2=\epsilon A_l+\sum_{i=1}^{a+1}w_iE_i.
$$

In homogeneous coordinates, we define
$$
T(Z)=
\begin{pmatrix}
\sqrt\epsilon\,B_l(z)\\
\big(\sqrt{w_i}\,Z_0^{l-i}H_i(z)\big)_{i=1}^a\\
\sqrt{w_{a+1}}\,Z_0^{l-a}B_a(z)
\end{pmatrix}.
$$
The entries of $T(Z)$ are homogeneous polynomials of degree $l$, and $T(1,0)=0$. For $\norm z=1$ and $b\in W_a$, we have
$$\norm{T(1,z)b}^2
=\epsilon A_l+\sum_{i=1}^{a+1}w_iE_i
=\norm b^2.
$$
Thus $T(1,z)^*T(1,z)=I_r$. By homogeneity, we obtain
$$
T(Z)^*T(Z)=|Z_0|^{2l}I_r\qquad\text{on }
\{\langle Z, Z \rangle_{1,n}=0\}.
$$

We order the columns of $T(Z)$ by decreasing $\gamma_1$. The order of columns with the same $\gamma_1$ is arbitrary.
We select the $r$ rows indexed by $\gamma+l\delta_1$ from the first block $\sqrt\epsilon B_l(z)$ and move these rows to the top of $T(Z)$ in the same order
as the corresponding columns.
If the entry in row $\gamma+l\delta_1$ and column
$\eta$ is nonzero, then $X^\eta$ divides
$X^{\gamma+l\delta_1}$.
Hence $\eta_j\leq\gamma_j$ for $j\geq2$. 
Since $|\eta|=|\gamma|=a$, we have
$$
\eta_1-\gamma_1
=\sum_{j=2}^n(\gamma_j-\eta_j)\geq0,
$$
and equality holds only if $\eta=\gamma$.
If $\eta_1>\gamma_1$, column $\eta$ comes before column
$\gamma$. Thus the first $r$ rows form a lower triangular
matrix.
Since the coefficient of $X^{l\delta_1}$ in $\zeta^l$
is $z_1^l$, the diagonal entry corresponding to $\gamma$ is
$$
\sqrt\epsilon\,\norm{X_1^l e_\gamma}\,z_1^l
=\sqrt{\epsilon\,\frac{a!(\gamma_1+l)!}
{(a+l)!\gamma_1!}}\,z_1^l.
$$
Thus none of the diagonal entries is divisible by $Z_0$.
The row permutation does not change $T^*T$.

Applying Lemma~\ref{cancel}, we obtain a proper polynomial map $f_a\colon\mathbb{B}^n\to\mathbb{B}^{N_a}$ with $f_a(0)=0$.
Since $r=\dim W_a$ and $N_a=m-r+1$, 
we have $d_a=\deg f_a =l\dim W_a$ and
\begin{align*}
	N_a &= \dim W_{a+l}+\sum_{i=1}^a(n\dim W_{a+i-1}-\dim W_{a+i})
	+\dim W_{2a}-\dim W_a+1\\
	&= 1+\dim W_{a+l}+(n-1)\sum_{j=a}^{2a-1}\dim W_j.
\end{align*}

Write $A\asymp B$ if $cB\leq A\leq CB$ for some positive constants $c,\ C$ depending only on $n$. 
Since
$$
\dim W_j=\binom{n+j-1}{n-1}\asymp j^{n-1}
$$
for $j\geq1$, we have $\sum_{j=a}^{2a-1}\dim W_j\asymp a^n$.
Since $l>a$, we have
$\dim W_{a+l}\asymp l^{n-1}$.
Thus
$$
N_a\asymp l^{n-1}+a^n.
$$
For $a\geq2$, we take $l=\lceil a^{n/(n-1)}\rceil$,
so that $l>a$ and $l^{n-1}\asymp a^n$.
Hence
\begin{equation}\label{Na}
N_a\asymp a^n,\qquad
d_a=l\dim W_a\asymp a^{n+1/(n-1)}.
\end{equation}

For $N\geq N_2+n^2$, let $a\geq2$ be the largest
integer such that $N_a+n^2\leq N$.
Then
$$
N_a+n^2\leq N<N_{a+1}+n^2.
$$
Combining with \eqref{Na}, we get $N\asymp a^n$.

Consider the polynomial map
$$
g\colon\mathbb{B}^n\longrightarrow\mathbb{B}^{N_a+n},\qquad
g(z)=\frac{1}{\sqrt2}\big(z,f_a(z)\big).
$$
Thus $g(0)=0$ and $\deg g=d_a$.
For $\norm z=1$, we have
$$
\norm{g(z)}^2
=\frac12\big(\norm z^2+\norm{f_a(z)}^2\big)=1,
$$
so $g$ is proper. 
Let $\pi\colon{\mathbb C}^{N_a+n}\to\mathbb C^n$ be the linear map defined by $\pi(u,v)=\sqrt{2}\,u$.
Since $\pi\circ g=\operatorname{id}_{\mathbb B^n}$, $g$ is injective.
Since $\pi$ is linear, differentiating gives $\pi\circ dg_z=I_n$ for every $z\in\mathbb B^n$.
Hence $dg_z$ has rank $n$ everywhere. Thus $g$ is a proper holomorphic embedding with a linear left inverse.

Let $V=\spn_{\mathbb{C}}g(\mathbb B^n)$ and $N'=\dim V$.
Since $\pi(V)=\mathbb{C}^n$, it follows that $n\leq N'\leq N_a+n$.
In any orthonormal coordinates on $V$, we may regard $g$ as a proper polynomial embedding into $\mathbb{B}^{N'}$ of the same degree $d_a$. Its components are linearly independent by the definition of $V$.

We can choose orthonormal coordinates on $V$ so that the first $n$ components of $g$ form an invertible linear map.
Let $A=\pi|_V$. Since $A$ maps $V$ onto $\mathbb{C}^n$, we have $\dim \operatorname{im}A^*=n$.
Consider the orthogonal decomposition
$$
V=\operatorname{im}A^*\oplus\ker A,
$$
and write $g=(h_1,h_2)$ with respect to this decomposition.
Since $Ah_2(z)=0$, we have $Ah_1(z)=Ag(z)=z$.
The restriction of $A$ to $\operatorname{im}A^*$ is a
linear isomorphism onto $\mathbb{C}^n$.
Thus $h_1$ is an invertible linear map.

To increase the target dimension, we use D'Angelo's partial tensor product \cite{DA88}.
Choose a component $g_k$ of maximal degree $d=\deg g$.
We replace $g_k$ by either of the following two blocks:
$$
(z_1g_k,...,z_ng_k),\qquad
\frac{1}{\sqrt2}(g_k,z_1g_k,...,z_ng_k).
$$
The two replacements increase the target dimension by $n-1$ and $n$, respectively.
On the unit sphere, both blocks have norm $|g_k(z)|$.
Thus both new maps are proper and vanish at the origin.
Since $d\geq2$, $g_k$ is not one of the first $n$ components of $g$.
Hence the first $n$ components are unchanged, and both new maps still have a linear left inverse.

In both cases, the degree of the new map is $d+1$.
Suppose that
$$
\sum_j a_jg_j(z)+g_k(z)\sum_{i=1}^n c_iz_i=0,
$$
where $a_k=0$ in the first case.
Let $\w g_k$ be the homogenization of $g_k$.
Comparing the terms of degree $d+1$, we obtain
$$
\w g_k(0,z)\sum_{i=1}^n c_iz_i=0.
$$
Since $\w g_k(0,z)\not\equiv0$, $c_1=\cdots=c_n=0$. Hence $\sum_j a_j g_j(z)=0$.
Since $g_j$ are linearly independent, we get $a_j=0$ for all $j$. Thus, the components of the new map are linearly independent.

From $N'\leq N_a+n$ and $N_a+n^2\leq N$, it follows that
$$
N-N'\geq N-N_a-n\geq n(n-1).
$$
Let $v$ be the remainder of $N-N'$ divided by $n-1$.
Then $0\leq v\leq n-2$ and $vn\equiv N-N'\pmod{n-1}$.
Moreover, $vn\leq n(n-2)<N-N'$. Hence we can write
$$
N-N'=u(n-1)+vn
$$
for some positive integer $u$.
We apply the first replacement $u$ times and the second
replacement $v$ times, and choose a maximum degree component in each step.
In this way, we obtain a proper polynomial embedding
$F\colon\mathbb{B}^n\to\mathbb{B}^N$ with $F(0)=0$ and linearly independent
components.
Since each replacement increases the degree by one, we have
$$
\deg F=d_a+u+v\geq d_a
\asymp a^{n+1/(n-1)}
\asymp N^{1+1/(n(n-1))}.
$$
This proves Theorem~\ref{lower}.
\hfill$\square$

For $n=3,4$, we give explicit ranges of $N$ for which D'Angelo's
conjecture fails. Take $a=1$ and $l\geq2$. By \eqref{poly}, $p(i)=(i+1)A_i$ is a polynomial of degree at most one. By linear interpolation at $0$ and $1$, we have
$$
(l+1)A_l=p(l)
=l p(1)-(l-1)p(0)
=2l A_1-(l-1)A_0.
$$
Hence
$$
\norm b^2=A_0
=A_l+\frac{2l}{l+1}(A_0-A_1).
$$

We now take
$$
T(Z)=
\begin{pmatrix}
B_l(z)\\[2pt]
\sqrt{\dfrac{2l}{l+1}}\,Z_0^{l-1}H_1(z)
\end{pmatrix}.
$$
As before, we select $n$ rows from $B_l(z)$ and move
them to the top of $T(Z)$. Then they form a lower triangular matrix with diagonal entries that are nonzero constant multiples of $z_1^l$.
Since $\dim\ker\mu_2=n^2-\dim W_2=\binom n2$,
the matrix $T(Z)$ has $\dim W_{l+1}+\binom n2$ rows
and $n$ columns.
Applying Lemma~\ref{cancel}, we obtain
a proper polynomial map fixing the origin with
$$
d=nl,\qquad
N=\dim W_{l+1}+\binom n2-n+1.
$$

As in Grundmeier's construction \cite[Theorem~2, p.~5]{Gr26}, for $l=2$, we have $(d,N)=(6,11)$ when $n=3$ and $(d,N)=(8,23)$ when $n=4$.
In both cases, $(n-1)d=N+1$.
Each application of the first replacement increases the
degree by one and the target dimension by $n-1$.
Repeating this replacement $j$ times gives a map of degree $d+j$
and target dimension $N+j(n-1)$. Hence
\[
(n-1)(d+j)=N+j(n-1)+1.
\]
Thus the conjecture still fails even if we add one zero
component.
For $n=3$, this covers all $N\geq11$.
For $n=4$, we obtain counterexamples for $N=23+3j$ and $N=24+3j$, where $j\geq0$.

To cover all sufficiently large target dimensions when $n=4$,
we use D'Angelo's partial tensor product \cite{DA88} again.
Let $G\colon\mathbb{B}^4\to\mathbb{B}^{23}$ be the map of degree $8$
constructed above.
We choose a component $g$ of degree $8$ in $G$ and replace it by $gG$.
Since $\norm{gG}=|g|$ on the unit sphere, the new map is proper.
Its target dimension is $22+23=45$ and degree is $16$ since $g^2$ is one of its components.

We apply the first replacement $j$ times and then add
up to two zero components.
For each $j\geq0$, we obtain maps of degree $d=16+j$
with target dimensions satisfying
$$
45+3j\leq N\leq47+3j.
$$
Since $3d=48+3j>N-1$, D'Angelo's conjecture fails for all $N\geq45$. Together with the case $N=44=23+3\cdot7$ obtained above, we conclude that the conjecture fails for every $N\geq44$ when $n=4$.

\bigskip
\noindent{\bf Acknowledgments:}
 The authors are especially grateful to Professor Xiaojun Huang for his continued
support and encouragement, and for his specific guidance on this
problem. We also thank Professor Sui-Chung Ng for helpful discussions
about this problem.
\bigskip

\noindent{\bf Declaration of AI Use:}
We would like to thank ChatGPT for suggesting the moving hyperplane argument
in Lemma~\ref{moving}, which helped us bound the order of vanishing
in terms of the target dimension. It also provided the construction
of the counterexamples in Theorem~\ref{lower} and helped polish
the manuscript. We independently verified all mathematical arguments
and take full responsibility for the content of the paper.

\noindent Jiaqing Chen, School of Mathematics and Statistics, Wuhan University, Wuhan, Hubei 430072,
China (jiaqingchen@whu.edu.cn);
\medskip

\noindent Yun Gao, School of Mathematical Sciences, Shanghai Jiao Tong University, Shanghai 200030,
China (gaoyunmath@sjtu.edu.cn);
\medskip

\noindent Wanke Yin, School of Mathematics and Statistics, Wuhan University, Wuhan, Hubei 430072,
China (wankeyin@whu.edu.cn);
\medskip

\begingroup\emergencystretch=1em
\noindent Pingsan Yuan, School of Mathematics and Statistics, Wuhan University, Wuhan, Hubei 430072,
China (pingsanyuan@whu.edu.cn).

\endgroup

\end{document}